\documentclass[11pt,a4paper,reqno]{amsart}
\usepackage[T1]{fontenc}
\usepackage{lmodern,amssymb,mathtools,microtype}
\usepackage[a4paper,textwidth=154mm,textheight=238mm,centering,headsep=6mm]{geometry}
\usepackage[hidelinks,pdfencoding=auto]{hyperref}
\hypersetup{pdftitle={Weak domination and convex order for Rademacher series},
 pdfauthor={Witold Bednorz and Rafa\l{} Martynek}}
\newtheorem{thm}{Theorem}[section]
\newtheorem{lem}[thm]{Lemma}
\newtheorem{cor}[thm]{Corollary}
\newtheorem{prop}[thm]{Proposition}
\numberwithin{equation}{section}
\newcommand{\E}{\mathbb E}
\newcommand{\PP}{\mathbb P}
\newcommand{\R}{\mathbb R}
\newcommand{\law}{\mathcal L}
\newcommand{\cx}{\preceq_{\rm cx}}
\newcommand{\lap}{\preceq_{\rm L}}
\newcommand{\ip}[2]{\langle #1,#2\rangle}
\newcommand{\gain}{\mathcal V}
\newcommand{\kl}{\mathrm{KL}}
\newcommand{\Id}{\mathrm{Id}}
\newcommand{\dd}{\,\mathrm d}
\newcommand{\absco}{\operatorname{absconv}}
\newcommand{\spn}{\operatorname{span}}
\newcommand{\dil}{64\sqrt{3}}
\newcommand{\la}{Lata{\l}a}
\allowdisplaybreaks[1]
\title[Weak domination for Rademacher series]{Weak domination and convex order\\ for Rademacher series}
\author[W. Bednorz]{Witold Bednorz}
\address{Institute of Mathematics, University of Warsaw, Banacha 2, 02-097 Warsaw, Poland}
\email{W.Bednorz@mimuw.edu.pl}
\author[R. Martynek]{Rafa{\l} Martynek}
\address{Institute of Mathematical Economics, SGH Warsaw School of Economics, Warsaw, Poland}
\subjclass[2020]{Primary 60E15, 60B11; Secondary 60G50, 60G17}
\keywords{Rademacher series, weak tail domination, convex order, log-concave tails, Bernoulli processes}
\date{December 21, 2026}
\begin{document}
\begin{abstract}
Let $X$ and $Y$ be almost surely convergent Rademacher series in a real
Banach space. If $\|u(X)\|_{2k}\le D\|u(Y)\|_{2k}$ for every continuous
linear functional $u$ and every positive integer $k$, then $X$ is dominated
in convex order by $64\sqrt{3}\,D Y$. In particular, this gives an
affirmative answer to a question of Oleszkiewicz about expected norms.
More generally, $X$ may be any symmetric random vector and
$Y=\sum_i \xi_i y_i$, where the $\xi_i$ are independent symmetric
variables with log-concave tails. The proof replaces each tail by a
log-concave density and uses Zhao's convex comparison theorem, for
which we give a proof with an explicit constant. We also obtain a
single coupling of two sign sequences which realizes a prescribed
linear comparison on an arbitrary coefficient subspace.
\end{abstract}
\maketitle

\section{Introduction}

Let $(\varepsilon_i)$ be independent symmetric signs, and suppose that the
series
\[
             X=\sum_i\varepsilon_i x_i,\qquad
             Y=\sum_i\varepsilon_i y_i
\]
converge almost surely in a real Banach space $E$. Oleszkiewicz asked
whether
\begin{equation}\label{tails}
 \PP\{|u(X)|\ge t\}\le\PP\{|u(Y)|\ge t\}
             \qquad(u\in E^*,\ t>0)
\end{equation}
implies $\E\|X\|\le C\E\|Y\|$ with a numerical constant $C$.
The question was recorded by \la{} \cite[p.~75]{L}. Only the marginal
laws of the two series matter. We prove a stronger assertion in which
the hypothesis involves only even moments and the conclusion holds
simultaneously for all continuous convex functions.

Throughout, random vectors in a Banach space are strongly measurable.
For integrable vectors we write $X\cx Y$ if
$\E f(X)\le\E f(Y)$ for every continuous convex $f:E\to\R$.
An affine minorant makes both expectations well defined, possibly infinite.
We write $X\lap Y$ if $\E e^{u(X)}\le\E e^{u(Y)}$ for every $u\in E^*$.
The two orders serve different purposes in the proof.

\begin{thm}\label{main}
Let $Y$ be an almost surely convergent Rademacher series in $E$ and let
$X$ be any symmetric random vector in $E$. If, for some $D>0$,
\begin{equation}\label{mom}
        \|u(X)\|_{2k}\le D\|u(Y)\|_{2k}
             \qquad(u\in E^*,\ k=1,2,\ldots),
\end{equation}
then, with $K=\dil$,
\begin{equation}\label{cxmain}
 X\cx KD Y,\qquad
 (\E\|X\|^p)^{1/p}\le KD(\E\|Y\|^p)^{1/p}\quad(1\le p<\infty).
\end{equation}
In fact, there is a coupling of the two laws for which
$\E[KD Y\mid X]=X$.
\end{thm}

In particular, integrating \eqref{tails} gives \eqref{mom} with $D=1$.
More generally, if the right hand side of \eqref{tails} is replaced by
$a\PP\{|u(Y)|\ge t/b\}$, where $a\ge1$ and $b>0$, one may take
$D=b\sqrt a$. The norm conclusion requires no symmetry of $X$: apply the
theorem to $\varepsilon X$ with an independent symmetric sign $\varepsilon$.
We make no claim of optimality for $K$.

Here is the argument for finite series. We use the following theorem of
Zhao \cite[Theorem~1.3]{Z}, in its centered form. The numerical constant
below follows from the proof in Section~\ref{entropysec}.

\begin{thm}[Zhao]\label{zhao}
Let $U,V$ be centered integrable vectors in a finite-dimensional real
space. If $U$ is log-concave and $V\lap U$, then $V\cx64U$.
The support of $U$ may lie in a proper subspace.
\end{thm}

Write $Y=B\varepsilon$ and let $R$ be uniform on $[-1,1]^n$. The key is
to use a different comparison in each direction:
\begin{equation}\label{cube}
           B\varepsilon\lap\sqrt3\,BR,\qquad BR\cx B\varepsilon .
\end{equation}
Indeed, for $t\in\R$,
\[
 \E e^{\sqrt3\,tR_1}
    =\sum_{k\ge0}\frac{3^k}{2k+1}\frac{t^{2k}}{(2k)!}
    \ge\cosh t,
\]
since $3^k\ge2k+1$. Independence gives the first comparison.
For the second, given $R$, choose independent signs with conditional means
$R_i$. Their unconditional law is uniform on the sign cube. Apply Jensen's
inequality conditionally on $R$.

By symmetry and the power series for $\cosh$, \eqref{mom} implies
$X\lap DY$. Thus the log-concavity of $BR$ and Theorem~\ref{zhao} give
\begin{equation}\label{quick}
       X\lap\sqrt3\,D BR\quad\Longrightarrow\quad
       X\cx K D BR\cx K D Y .
\end{equation}
To justify the finite-dimensional reduction, restrict first to a separable
closed subspace containing $X$ almost surely and all the $y_i$. Apply
\eqref{mom} at $k=1$ to a countable norming family on the quotient by
$\spn\{y_i:1\le i\le n\}$, pulled back and extended by Hahn--Banach.
Thus $X$ belongs to this span almost surely. Notice that the first order in
\eqref{cube} cannot be replaced by convex order with this constant:
$\E|\sqrt3 R_1|=\sqrt3/2<1$.

\subsection*{The coefficient space}
\la{} \cite[Definition~2 and Proposition~1]{L} gave a criterion for the
comparison of expected norms in terms of generators in $E^*$, and
in Remark~3 pointed to the Bernoulli conjecture. The Bernoulli theorem
\cite[Theorem~1.1 and Corollary~1.2]{BL} gives a decomposition and
a convex hull description in the ambient coefficient space $\ell_2$.
There is a distinction between that space and the range of
\[
           Q:E^*\longrightarrow\ell_2,\qquad Q u=(u(y_i))_i.
\]
To apply \eqref{mom} to a generator directly one needs a preimage under
$Q$, whereas the ambient description does not specify such preimages.
In \cite[Section~5, Theorem~5 and Corollary~3]{BM} we treated
the case of a dense coefficient span for the linear process comparison
and the case of an onto map $Q$ for the Banach space application.
The argument in \eqref{quick} compares the images directly and makes
no assumption on $Q$. Section~\ref{apps} also gives generators in the
original span, using a separate result of Zhao.

For a Gaussian reference, the passage from directional bounds to convex
order was studied by van Handel \cite{vH} and Song and Talagrand \cite{ST}.
The decisive input here is Zhao's extension to joint log-concavity.
For clarity we include a proof of the precise version we use.
It follows Zhao's common-label and Gibbs arguments
\cite[Sections~3, 4 and 6]{Z}. We specialize the translation estimate to
one convex test, use an approximate maximizer in place of a convex envelope,
and choose the parameters so that two sums telescope on dyadic scales.
The application to series is independent of the Sudakov minoration
part of \cite{Z}.

Prescribing the distribution of an index is also central to the
work of Hu, Wang and Wu \cite{HWW} and in our work with Meller
\cite{BMM} on canonical processes with independent coordinates having
log-concave tails. There the aim is to evaluate the supremum of a
given process. Here we compare two laws and retain the same label
probabilities for both. In Theorem~\ref{coupling} this yields a
single operator acting on a whole subspace of Rademacher series.

\section{From log-concave tails to log-concave laws}
\label{series}

We say that a symmetric real random variable $\xi$ has \emph{log-concave
tails} if $S(t)=\PP\{|\xi|\ge t\}$ is log-concave on $[0,\infty)$,
with $S(0)=1$. This convention includes symmetric signs. Such a variable, unless
identically zero, has no atom at zero, by log-concavity at the origin.
It has moments of every order, since either it is bounded or its tail
is eventually bounded by a decreasing exponential.

\begin{lem}\label{scalar}
For a nonzero $\xi$ as above put $m=\E|\xi|$ and let $\eta$ have density
\[
                         \frac{S(|x|)}{2m},\qquad x\in\R.
\]
Then $\eta$ is symmetric and log-concave, and
\begin{equation}\label{sca}
 |\eta|\le_{\rm st}|\xi|,\qquad
 \xi\cx2\eta,\qquad
 \|\xi\|_{2k}\le\sqrt3\,\|\eta\|_{2k}\quad(k\ge1).
\end{equation}
Here $\le_{\rm st}$ denotes the usual stochastic order.
\end{lem}
\begin{proof}
Normalization follows from the tail integral formula, and log-concavity follows
from monotonicity and log-concavity of $S$. Since $S(0)=1$, interpolation
between $0$ and $t+s$ at both $s$ and $t$ yields
$S(t+s)\le S(t)S(s)$. Consequently
\[
             \PP\{|\eta|\ge t\}
           = \frac1m\int_0^\infty S(t+s)\dd s\le S(t).
\]
For the other direction, let $A$ have the size-biased law of $|\xi|$,
that is, $\E h(A)=\E[|\xi|h(|\xi|)]/m$, and let $R$ be independent
and uniform on $[-1,1]$. Conditioning on $A$ shows that $AR$ has
the law of $\eta$. For increasing bounded $h$, the covariance of
$|\xi|$ and $h(|\xi|)$ is nonnegative, so $|\xi|\le_{\rm st}A$.
With an independent symmetric sign $\delta$ this gives
$\xi\cx\delta A$, since the even part of a convex function is
nondecreasing on the positive half-line. Conditioning $2AR$ on
$(A,\operatorname{sign} R)$ now gives $\delta A\cx2\eta$. Finally,
\[
   \E|\eta|^{2k}=\frac{\E A^{2k}}{2k+1}
                    \ge\frac{\E|\xi|^{2k}}{2k+1}.
\]
Use $2k+1\le3^k$ to conclude.
\end{proof}

We take $\eta=0$ if $\xi=0$. Let $(\xi_i)$ be independent symmetric
variables with log-concave tails, let $(\eta_i)$ be independent with
the corresponding laws from Lemma~\ref{scalar}, and fix $y_i\in E$.
For the finite sums $Y_n=\sum_{i\le n}\xi_i y_i$ and
$U_n=\sum_{i\le n}\eta_i y_i$, we have
\begin{equation}\label{sandwich}
 U_n\cx Y_n\cx 2U_n,\qquad
 \|u(Y_n)\|_{2k}\le\sqrt3\,\|u(U_n)\|_{2k}\quad(u\in E^*).
\end{equation}
For the convex comparisons, replace the coordinates one at a time,
conditioning on the others. For the moment bound, expand the even
power. Only even exponents survive, so every term is nonnegative
and the accumulated factor is at most $3^k$.

\begin{lem}\label{limit}
If $Y_n$ converges almost surely to $Y$, then $U_n$ converges almost
surely to a vector $U$. Both convergences hold in every $L^p$,
$1\le p<\infty$. In particular, the moment comparison in
\eqref{sandwich} passes to the limit, as do the convex comparisons
for Lipschitz convex tests.
\end{lem}
\begin{proof}
For each finite index interval $J$ couple the magnitudes coordinatewise
so that $|\eta_i|\le|\xi_i|$, independently across $i$. Use independent
common signs. Given the magnitudes, order the terms by decreasing
ratios $|\eta_i|/|\xi_i|$ (put $0/0=0$). Partial summation writes the
contracted sum as a convex combination of zero and partial sums of
the original series in this order. L\'evy's maximal inequality therefore
gives
\begin{equation}\label{levy}
 \PP\Big\{\Big\|\sum_{i\in J}\eta_i y_i\Big\|>t\Big\}
 \le2\PP\Big\{\Big\|\sum_{i\in J}\xi_i y_i\Big\|>t\Big\}.
\end{equation}
Indeed, after the first crossing of $t$, symmetry of the remaining sum
gives conditional probability at least $1/2$ of finishing outside
the ball. The right side in \eqref{levy} goes to zero uniformly over
intervals in the tail. Applying the same maximal inequality in the
original order to the $\eta_i y_i$ gives almost sure convergence:
choose starting indices with summable probabilities of maximal
oscillations larger than $2^{-j}$.

The laws of $U_n$ are log-concave on their finite-dimensional spans.
For any such vector $W$, if
$d=\PP\{\|W\|>t\}\le1/4$, then
\begin{equation}\label{borell}
     \PP\{\|W\|>(1+2v)t\}\le d\,3^{-v}\quad(v>0).
\end{equation}
Indeed, $\|x\|\le t$ and $\|y\|>(1+2v)t$ imply
$\|(vx+y)/(1+v)\|>t$. Log-concavity gives the bound
$d(d/(1-d))^v$ by first taking compact subsets of the two events.
Choose $t$ uniformly for $U_n$, using convergence in probability.
Thus all their norm moments are uniformly bounded. By \eqref{sandwich}
so are those of $Y_n$. Uniform integrability proves the assertions.
\end{proof}

\begin{thm}\label{general}
Let $K=\dil$ and let $Y=\sum_i \xi_i y_i$ converge almost surely,
with independent symmetric $\xi_i$ having log-concave tails. If a symmetric $X$ satisfies
\eqref{mom}, then all the conclusions of Theorem~\ref{main} hold.
More generally it suffices that $X\lap DY$, without assuming symmetry.
\end{thm}

\begin{proof}
Under \eqref{mom}, symmetry and monotone convergence of the $\cosh$
series give $X\lap DY$. Similarly, Lemma~\ref{limit} gives
$Y\lap\sqrt3 U$. Every $u(Y)$ has an exponential moment near zero:
use $Y_n\cx2U_n$, the uniform estimate \eqref{borell} and Fatou's lemma.
Thus every $u(X)$ is integrable and centered, by differentiating the
Laplace inequality at zero from both sides.

For any continuous linear map $T:E\to\R^d$, $TU$ is log-concave as
a weak limit of the log-concave vectors $TU_n$. Indeed, apply the
log-concavity inequality to open neighborhoods of two compact sets
and the closed neighborhood of their interpolated set of the same
radius. Use the Portmanteau theorem and let the radius decrease to zero.
Apply Theorem~\ref{zhao} to obtain
\begin{equation}\label{proj}
                  TX\cx KD\,TU\cx KD\,TY .
\end{equation}
For the second comparison, Lemma~\ref{limit} gives the assertion for
finite maxima of affine functions. Every finite convex function on
$\R^d$ is an increasing limit of such maxima: take supporting planes
at a countable dense set and use local boundedness of subgradients.
Subtract the first plane and apply monotone convergence.

We give the passage from \eqref{proj} to a single coupling. Work in a
separable closed subspace containing all vectors almost surely, extending
functionals by Hahn--Banach. Choose a countable norming family $(u_j)$
in the dual unit ball and put $T_d x=(u_1(x),\ldots,u_d(x))$.
Taking the maximum norm to the power $p$ in \eqref{proj} and letting
$d$ increase proves the norm estimate, in particular $\E\|X\|<\infty$.

By Strassen's theorem \cite{Str}, couple $T_d X$ and $T_d Y$ so that
$\E[KD\,T_dY\mid T_d X]=T_d X$. Lift this coupling to the original
laws by sampling from their respective conditional distributions given
the projections. The resulting couplings are tight, since their marginals
are fixed. Pass to a weakly convergent subsequence. For every $m\ge j$
and bounded continuous $h$ on $\R^m$ the identities
\[
           \E\big[h(T_m X)u_j(KD Y-X)\big]=0
\]
hold for $d\ge m$ and pass to the limit by uniform integrability, again
by the fixed marginals. The $u_j$ generate the Borel $\sigma$-field,
since they determine distances and the space is separable. A monotone
class argument and the norming property give $\E[KD Y\mid X]=X$.
Conditional Jensen finishes the proof.
\end{proof}

\begin{cor}\label{tailresult}
Under the hypotheses of Theorem~\ref{general}, for every $t>0$,
\[
           \PP\{\|X\|>2KD t\}\le8\,\PP\{\|Y\|>t\}.
\]
\end{cor}
\begin{proof}
By \eqref{proj} and monotone convergence for the finite norming
families,
\[
 \PP\{\|X\|>2KD t\}
 \le t^{-1}\E(\|X\|/(KD)-t)_+
 \le t^{-1}\E(\|U\|-t)_+ .
\]
Inequality \eqref{levy} gives $d=\PP\{\|U\|>t\}\le2\PP\{\|Y\|>t\}$
by passing to the limit at common continuity points and then by right
continuity. If $d>1/4$ there is nothing to prove. Otherwise
\eqref{borell} holds for $U$ by applying it to $\|T_m U\|_\infty$ and
letting $m\to\infty$. Integration bounds the last expression by
$2d/\log 3$.
\end{proof}

\section{Consequences for the coefficient space}\label{apps}

\subsection{Linear maps on arbitrary subspaces}
Throughout this section $K=\dil$. For $t\in\ell_2$ put $B_t=\sum_jt_j\varepsilon_j$ and let
$b(T)=\sup_{F\subset T,\;0<|F|<\infty}\E\max_{t\in F}B_t$
for nonempty $T\subset\ell_2$.

\begin{cor}\label{coeff}
Let $H\subset\ell_2$ be any linear subspace and $\varphi:H\to\ell_2$
a linear map. Suppose
\begin{equation}\label{cond}
        \|B_{\varphi(t)}\|_{2k}\le D\|B_t\|_{2k}
           \qquad(t\in H,\ k\ge1).
\end{equation}
Then $b(\varphi(T))\le KD b(T)$ for every nonempty $T\subset H$.
In fact, for $t_1,\ldots,t_m\in H$ and $c_i\in\R$,
\[
 \E\max_{i\le m}(B_{\varphi(t_i)}+c_i)
       \le\E\max_{i\le m}(KD B_{t_i}+c_i).
\]
\end{cor}
\begin{proof}
Apply Theorem~\ref{main} to the two columns of scores. A functional
with coefficients $a_i$ tests \eqref{cond} at $\sum_i a_i t_i\in H$.
Take the convex maximum with the stated offsets, then set the offsets
to zero and take the supremum over finite subsets.
\end{proof}

This removes the density assumption from \cite[Theorem~5]{BM};
see (31) there, or (27) in the preprint. The proof uses \eqref{cond} on \emph{all}
linear combinations. For instance, the
transition used in Section~\ref{entropysec} tests
$t_i-\sum_jP_{ij}t_j$, where $P$ is a stochastic matrix. Control of
the individual increments $t_i-t_j$ does not give the needed estimate
for their average by the triangle inequality, since cancellation on
the reference side would be lost.

\subsection{One coupling for the whole subspace}
There is a converse to the conditional Jensen argument, up to the same
numerical factor. It realizes the given map on the Rademacher functions
by a single positive operator.

\begin{thm}\label{coupling}
Let $H,\varphi$ and $D>0$ satisfy the assumptions of
Corollary~\ref{coeff}. There is a coupling of two sequences
$\varepsilon,\delta$, each with the product Rademacher law, such that
\begin{equation}\label{common}
 \E\left[\sum_j t_j\delta_j\,\middle|\,\varepsilon\right]
    =\frac{1}{KD}\sum_j\varphi(t)_j\varepsilon_j
                \quad\text{in } L^2,\qquad t\in H .
\end{equation}
Conversely, if \eqref{common} holds with $KD$ replaced by $L>0$, then
$\|B_{\varphi(t)}\|_p\le L\|B_t\|_p$ for all $t\in H$ and $p\ge1$.
\end{thm}
\begin{proof}
First fix $t_1,\ldots,t_m\in H$. As in
Corollary~\ref{coeff}, apply Theorem~\ref{main} to
\[
  X=\Big(\sum_j\varphi(t_i)_j\varepsilon_j\Big)_{i\le m},\qquad
  Y=\Big(\sum_j t_{ij}\delta_j\Big)_{i\le m}.
\]
Given a coupling with $\E[KD Y\mid X]=X$, sample the two sign sequences
independently conditional on $(X,Y)$, using their respective conditional
laws given $X$ and given $Y$. Then $\E[KD Y\mid\varepsilon]=X$ because
$\varepsilon$ and $Y$ are conditionally independent given $X$.

The set of couplings of the two product laws is weakly compact.
For a fixed $t$, condition \eqref{common} is closed on this set.
Indeed, test it against bounded cylinder functions of $\varepsilon$.
After truncation of both series these are continuous integral constraints,
and the truncation errors tend to zero uniformly over the couplings by
Cauchy--Schwarz and the fixed marginals. Cylinder functions are dense in
$L^2$ of the first marginal. The finite intersection property now gives
one coupling for all $t$. The converse is conditional Jensen.
\end{proof}

Thus $f\mapsto \E[f(\delta)\mid\varepsilon]$ is a positive,
constant-preserving contraction on every $L^p$, $1\le p\le\infty$,
whose restriction to $\{B_t:t\in H\}$ implements $\varphi/(KD)$.
No assertion is made that the operator maps the entire first Rademacher
chaos into itself.

\subsection{A bounded subgaussian lift}
Suppose $Y=B\delta$ with $B:\R^n\to E$ linear and $\delta$ uniform on
$\{-1,1\}^n$. In the coupling of Theorem~\ref{main}, sample $\delta$
conditionally on $Y$ from its original conditional law. The single
random vector
\[
           W=KD\,\E[\delta\mid X]
\]
satisfies
\begin{equation}\label{lift}
 BW=X,\qquad \|W\|_\infty\le KD,\qquad
 \E e^{\ip{a}{W}}\le\exp\big((KD)^2\|a\|_2^2/2\big)
       \quad(a\in\R^n).
\end{equation}
Indeed, $W\cx KD\delta$ by conditional Jensen, and the final bound
uses $\cosh t\le e^{t^2/2}$. The lift is a measurable function of
$X$, with no restriction on $\ker B$. In particular, it does not
require selecting a different representative for each $a$.

\subsection{Generators in the original span}
The same change of variables also gives a direct proof of the
regularity assertion in \cite[Remark~3]{L}.
This subsection alone uses Zhao's ordered convex hull theorem
\cite[Theorem~1.2]{Z}. Constants denoted by $C$ here are numerical
and may change at each occurrence. Write $p_j=\log(e+j)$ and
$\absco A=\operatorname{conv}(A\cup(-A))$.

\begin{prop}\label{reg}
Let $Y$ be as in Theorem~\ref{general}.
For any nonempty finite $T\subset E^*$ there are $v_j\in\spn T$,
$1\le j\le m$, with $m\le |T|+\lceil\sqrt{|T|}\rceil$, such that
\begin{equation}\label{gen}
       T\subset\absco\{v_j:1\le j\le m\},\qquad
       \|v_j(Y)\|_{p_j}\le C\,\E\max_{u\in T}|u(Y)|.
\end{equation}
Moreover, there are $w_j\in E^*$, $j\ge1$, with
\[
  B_{E^*}\subset
    \overline{\absco\{w_j:j\ge1\}}^{\,d_Y},\qquad
  \|w_j(Y)\|_{p_j}\le C\,\E\|Y\|,\qquad
  d_Y(u,v)=\|(u-v)(Y)\|_2 .
\]
In particular $Y$ is regular in the sense of \cite[Definition~2]{L}.
\end{prop}
\begin{proof}
Apply \cite[Theorem~1.2]{Z} with $r=1$ to the log-concave column
$(u(U))_{u\in T}$ and the coordinate functionals on $\R^T$.
Pull the generators back along $x\mapsto(u(x))_{u\in T}$.
The inclusion is algebraic, even if the law of the column is singular.
By \eqref{sandwich} and Lemma~\ref{limit}, for $p\ge1$ we have
$\|v(Y)\|_p\le2\|v(U)\|_p$ and
$\E\max_T|u(U)|\le\E\max_T|u(Y)|$, proving \eqref{gen}.

For the second assertion restrict first to the separable closed span of
the coefficients and extend the functionals back by Hahn--Banach.
Write $M=\E\|Y\|$ and assume $M>0$, the zero case being immediate.
The dual ball is compact metrizable in the weak star topology. Choose
maps $\pi_k$ into finite nets in this ball, converging uniformly to
the identity in a compatible metric, so that
\[
     \E\sup_{u\in B_{E^*}} |(u-\pi_k u)(Y)|\le 4^{-k}M,\qquad k\ge1 .
\]
Indeed, for each fixed $y$ evaluation at $y$ is uniformly continuous
on the dual ball, and the error is bounded by $2\|y\|$. One can use
nearest net points; the supremum is measurable since it is a Lipschitz
function of $y$. Set $\pi_0=0$.

Apply \eqref{gen} to the finite sets
$T_k=\{\pi_k u-\pi_{k-1}u:u\in B_{E^*}\}$. Their generators $v_{kj}$
satisfy $\|v_{kj}(Y)\|_{p_j}\le C4^{-k}M$. Put
$w_{2^{k-1}(2j-1)}=2^k v_{kj}$, filling unused positions with zeros.
For every $v\in E^*$ and $r\ge p\ge1$,
\[
       \|v(Y)\|_r\le 2\|v(U)\|_r
              \le C(r/p)\|v(U)\|_p\le C(r/p)\|v(Y)\|_p .
\]
For the middle inequality suppose $\|v(U)\|_p>0$. For
$t=4\|v(U)\|_p$ and $d=\PP\{|v(U)|>t\}$, Markov's inequality gives
$d/(1-d)\le3^{-p}$. By the proof of
\eqref{borell}, $|v(U)|$ is stochastically dominated by
$t(1+2A/(p\log 3))$ for a standard exponential $A$, and
$\|A\|_r\le\lceil r\rceil$. As $p_{2^{k-1}(2j-1)}\le p_j+k\log2$, the new
moments cost at most $C(1+k)2^{-k}M$. Finally, $\pi_n u$ belongs to
the absolute convex hull of the $w_j$ since $\sum_{k\le n}2^{-k}\le1$.
It converges to $u$ in $d_Y$ by dominated convergence.
\end{proof}

\section{A dyadic proof of the convex comparison}\label{entropysec}

We prove Theorem~\ref{zhao} to make the constant and the role of the
coefficient space explicit. For a comparison up to an unspecified universal constant
one can invoke \cite[Theorem~1.3]{Z} directly. The three main steps are
the common-label interpolation of \cite[Section~3.4]{Z},
the averaged supporting plane of \cite[Lemma~4.2]{Z}, and the change
of scores of \cite[Section~6]{Z}. We give all three steps for the
parameters needed here.

\subsection{Selection with prescribed probabilities}
Fix a strictly positive probability row $q=(q_i)_{i=1}^m$.
A selector is a random probability row $r$ with $\E r=q$.
It describes a random label with conditional probabilities $r_i$;
its unconditional distribution is prescribed. For an integrable
random column $A$ of length $m$ put
\[
 I(r)=\E\kl(r\|q)=\E\sum_i r_i\log(r_i/q_i),\qquad
 F_s(A)=\sup_{\E r=q}\{\E[(r-q)A]-s I(r)\},
\]
and $\gain_q(A)=F_0(A)$. Here $s\ge0$, $0\log0=0$, and $\kl$ denotes relative entropy.
Conditioning $r$ on $A$ preserves the gain and can only decrease
$I(r)$, so $F_s$ depends only on the law of $A$.
It is invariant under deterministic shifts of $A$, nonnegative and
nonincreasing in $s$. It is continuous at zero since
$I(r)\le-\sum_iq_i\log q_i$. Testing with the same selector shows
that for columns on one space,
\begin{equation}\label{subadd}
 F_{as+bt}(aA+bB)\le a F_s(A)+b F_t(B)
                  \qquad(a,b,s,t\ge0).
\end{equation}
If $\|A\|_\infty\le M$ almost surely and $s>0$, then
\begin{equation}\label{free}
  F_s(A)\le\E\left[s\log\sum_i q_i e^{A_i/s}-qA\right]
              \le M^2/(2s).
\end{equation}
The first inequality is the entropy inequality on the labels; the
second follows by Taylor expansion since the second derivative of
$\log\sum q_i e^{v A_i}$ is a variance bounded by $M^2$.
For general integrable $A$, $F_s(A)\to0$ as $s\to\infty$ by truncation,
using $|F_s(A)-F_s(B)|\le2\E\|A-B\|_\infty$.

\subsection{Translation by an approximate maximizer}
For a probability $\rho$ write $\rho h=\int h\dd\rho$.
The next inequality is a specialization of \cite[Corollary~3.4]{Z}.
We prove it directly, keeping the test function fixed.

\begin{lem}\label{translate}
Let $\rho$ be log-concave with compact support $S\subset\R^m$.
For any affine $v$ and finite convex $G$ on $\R^m$,
\begin{equation}\label{trans}
 2\log\rho(e^{v/2})+6\log\rho(e^{-G(6\,\cdot)/6})
       \le\sup_{z\in\R^m}\log\int e^{v(x)-G(x-z)}\dd\rho(x).
\end{equation}
\end{lem}

\begin{proof}
For probability laws $\mu,\nu$ on $S$ with finite relative entropies
$D_\mu=\kl(\mu\|\rho)$, $D_\nu=\kl(\nu\|\rho)$, set
\[
 J(\mu,\nu)=\min_{\pi\in\Pi(\mu,\nu)}
        D_{\law_\pi((6X+Y)/7)},\qquad
 C(\mu,\nu)=6D_\mu+2D_\nu-7J(\mu,\nu),
\]
where $\Pi(\mu,\nu)$ is the set of couplings of $X\sim\mu,Y\sim\nu$.
We use
\begin{equation}\label{interp}
       0\le 7J(\mu,\nu)\le6D_\mu+D_\nu,\qquad C(\mu,\nu)\ge D_\nu .
\end{equation}
To verify this, use $D_\lambda=\sup_{h\in C(S)}
(\lambda h-\log\rho(e^h))$, the entropy variational formula on a
compact space. This formula follows by truncating the logarithm of the
density and approximating bounded tests in $L^1(\lambda+\rho)$ by
uniformly bounded continuous functions; for a singular part take
increasing multiples of the indicator of a $\rho$-null set.
Lower semicontinuity and compactness give attainment. Sion's theorem
\cite{Si} interchanges the minimum over the compact convex set of
couplings and the supremum over $h$: the expression is continuous
affine in the coupling and continuous concave in $h$.
Kantorovich duality for continuous costs on compact spaces \cite{Vi}
then gives the supremum of $\mu f+\nu g-\log\rho(e^h)$ over continuous
$f,g,h$ with
\[
              f(x)+g(y)\le h((6x+y)/7)\qquad(x,y\in S).
\]
Pr\'ekopa--Leindler for $\rho$ \cite{Pr} gives
$\log\rho(e^h)\ge(6/7)\log\rho(e^{7f/6})+(1/7)\log\rho(e^{7g})$.
The entropy inequality for $\mu$ and $\nu$ proves \eqref{interp}.
All these arguments work in the affine hull of $S$.

Write $m_\mu,m_\nu$ for the means and put $z=m_\nu-6m_\mu$. Define
\[
 A(\mu,\nu)=\nu v-\mu[G(6\,\cdot)]
               -\log\int e^{v(x)-G(x-z)}\dd\rho(x).
\]
By Pr\'ekopa's marginal theorem the integral is log-concave in $z$,
so $A$ is convex in the pair. It is bounded because all arguments
range over compact sets. Fix $\epsilon>0$ and choose a pair with
$A-C$ within $\epsilon$ of its supremum over finite-entropy pairs.
The supremum is finite by \eqref{interp} and the trial pair $(\rho,\rho)$.
For \emph{every} splitting $\mu=\sum q_i\mu_i$, $\nu=\sum q_i\nu_i$
with the same positive weights, we have
\begin{equation}\label{eps}
 C(\mu,\nu)\le\sum_i q_i C(\mu_i,\nu_i)+\epsilon .
\end{equation}
Indeed, $A(\mu,\nu)\le\sum q_i A(\mu_i,\nu_i)$ and each
$(A-C)(\mu_i,\nu_i)$ is at most $(A-C)(\mu,\nu)+\epsilon$.
The component entropies are finite since their density ratios to the
parent laws are bounded. Thus a single near maximizer controls all choices of labels.

Suppose first $G(x)=\max_{i\le N}(u_i(x)+c_i)$ with linear forms $u_i$.
The entropy inequality for $\nu$ and \eqref{interp} give
\begin{equation}\label{remainder}
 A-C\le\E G(Y-z)-\E G(6X)
                   \le\gain_q(V)-6\gain_q(U),
\end{equation}
where $U_i=u_i(X-m_\mu)$, $V_i=u_i(Y-m_\nu)$, and $q$ is the law
of the first maximizing index for $G(Y-z)$. Delete unused labels.
The offsets $c_i+6u_i(m_\mu)$ are the same in both maxima. The first
one is attained by a selector of law $q$, while the second dominates
the payoff of any selector of this law. This proves the last inequality.

Choose arbitrary selectors $\ell(X),r(Y)$ with marginal $q$. Draw a
common label $L$ of law $q$, and given $L=i$ use a minimizing coupling
for $J(\mu_i,\nu_i)$, where
\[
        \dd\mu_i=\frac{\ell_i}{q_i}\dd\mu,\qquad
        \dd\nu_i=\frac{r_i}{q_i}\dd\nu .
\]
Then the conditional laws of $L$ given $X$ and given $Y$ are respectively
$\ell$ and $r$. Write $Z=(6X+Y)/7$ and let $p(Z)$ be the conditional law
of $L$ given $Z$. The entropy chain rule gives
\[
 \sum_iq_i D_{\mu_i}=D_\mu+I(\ell),\qquad
 \sum_iq_i D_{\nu_i}=D_\nu+I(r),
\]
\[
 \sum_iq_i J(\mu_i,\nu_i)
     =D_{\law(Z)}+I(p)\ge J(\mu,\nu)+I(p).
\]
Substitution into \eqref{eps} yields
$7I(p)\le6I(\ell)+2I(r)+\epsilon$. Since $6U+V$ is a function of $Z$,
its payoff with $p$ equals $6\E[\ell U]+\E[rV]$. Therefore
\begin{align*}
 6(\E[\ell U]-sI(\ell))+\E[rV]-2sI(r)
       &\le F_{7s}(6U+V)+s\epsilon\\
       &\le 6 F_{s/2}(U)+F_{4s}(V)+s\epsilon,
\end{align*}
by \eqref{subadd}. The final expression depends on the marginals alone.
Optimizing the selectors independently gives
\[
 F_{2s}(V)-F_{4s}(V)\le6(F_{s/2}(U)-F_s(U))+s\epsilon .
\]
Sum at $s=T,T/2,T/4,\ldots$ and use continuity at zero. Dropping
$-6F_T(U)$ and using \eqref{remainder} and \eqref{free}, we obtain
\[
 \sup(A-C)\le\epsilon+F_{4T}(V)+2T\epsilon
             \le (1+2T)\epsilon+\frac{M^2}{8T},
 \qquad M=\max_i\sup_{x\in S}|u_i(x)|.
\]
Shift invariance allows $V_i$ to be replaced by $u_i(Y)$ in
\eqref{free}; hence $M$ does not depend on the pair or on $q$.
Let $\epsilon\downarrow0$ and then $T\to\infty$.

We have proved $A\le C\le6D_\mu+2D_\nu$ for every finite-entropy
pair. With this pair \emph{fixed}, approximate a finite convex $G$
uniformly on $6S\cup(S-z)$ by maxima of finitely many supporting
planes. This is possible by continuity and compactness. Passing to
the limit proves the same bound for $G$. Only now take
\[
 \frac{\dd\nu}{\dd\rho}=\frac{e^{v/2}}{\rho(e^{v/2})},
 \qquad
 \frac{\dd\mu}{\dd\rho}=\frac{e^{-G(6\,\cdot)/6}}{\rho(e^{-G(6\,\cdot)/6})}.
\]
Substitution and cancellation prove \eqref{trans}, in fact at
$z=m_\nu-6m_\mu$.
\end{proof}

\subsection{An averaged supporting plane}
Let $\rho$ still have compact support, let $f$ be a smooth concave
function on $\R^m$ with $\rho(e^f)=1$, and put $\lambda=e^f\rho$.
Set
\[
 L(y)=\int [f(x)+\ip{\nabla f(x)}{y-x}]\dd\lambda(x),\qquad \psi=L-f .
\]
Then $L$ is affine and $\psi$ is nonnegative and convex. We claim that
\begin{equation}\label{tangent}
                  2\log\rho(e^{L/2})\le-6\log\rho(e^{-\psi}).
\end{equation}
Indeed, by convexity of the perspective $(r,y)\mapsto r\psi(y/r)$
and Pr\'ekopa's theorem,
\[
 (r,z)\longmapsto
    \log\int\exp\{L(x)-r\psi((x-z)/r)\}\dd\rho(x),\qquad r>0,
\]
is concave. It vanishes at $(1,0)$. Its derivatives there vanish too:
\[
    \lambda(\nabla\psi)=0,\qquad
    \int(\psi(x)-\ip{x}{\nabla\psi(x)})\dd\lambda(x)=0 .
\]
These are respectively the slope and intercept identities defining
$L$. Compact support permits differentiation. Hence the displayed
function is nonpositive. Taking $r=6$ and applying \eqref{trans}
with $v=L$ and $G(y)=6\psi(y/6)$ proves \eqref{tangent}.

\subsection{Gibbs selectors}
For \emph{any} centered integrable column $U$ and $t>0$, set
\[
 \Phi(x;c)=t\log\sum_i q_i e^{(x_i+c_i)/t},\qquad
 \ell_i(x)=q_i e^{(x_i+c_i-\Phi(x;c))/t}.
\]
Choose $c$ minimizing $\E\Phi(U;c)$ subject to $qc=0$.
This continuous function is coercive on that hyperplane, since it is
at least $\max_i(c_i+t\log q_i)$. Its second derivative in direction
$h$ is the expectation of the variance of the $h_i$ under $\ell(U)$
divided by $t$. Thus the minimum is unique and the gradient condition
gives $\E\ell(U)=q$. Write $\Phi(x)=\Phi(x;c)$ at the optimum.
For every selector $r$,
\begin{equation}\label{gibbs}
 t\E\kl(r\|\ell(U))=t I(r)-\E[rU]+\E\Phi(U).
\end{equation}
In particular $\ell(U)$ attains $F_t(U)=\E\Phi(U)$. This applies
without any density or nondegeneracy assumption.

Define a stochastic matrix $P$ by
\[
                q_iP_{ij}=\E[\ell_i(U)\ell_j(U)].
\]
Then $qP=q$. For every selector $r$ with marginal $q$, on any
probability space,
\begin{equation}\label{markov}
     I(rP)\le I(r),\qquad
     I(rP)\le\sum_i q_i\kl(P_i\|q)\le I(\ell).
\end{equation}
The first inequality is data processing. Use convexity for the mixture
of rows $P_i$, then for $P_i=\E[(\ell_i/q_i)\ell]$, to obtain the others.
In particular $F_t(PA)\le F_t(A)$ for every integrable column $A$,
by using $rP$ as a selector for $A$.

\begin{lem}[Transition bound, cf.\ {\cite[(6.3)]{Z}}]\label{transition}
Let $U$ be centered and log-concave, $\ell,P$ as above,
$D_t=F_t(U)-F_t(PU)$ and $\Lambda_U(a)=\log\E e^{aU}$ for a row $a$.
With $e_i$ the $i$th coordinate row,
\begin{equation}\label{transitioneq}
      2t\sum_i q_i\Lambda_U\big((e_i-P_i)/(2t)\big)
                        \le6 D_t+5t I(\ell).
\end{equation}
\end{lem}
\begin{proof}
First suppose $\rho=\law(U)$ has compact support.
The functions $f_i(x)=\log(\ell_i(x)/q_i)$ are smooth and concave
with $\rho(e^{f_i})=1$. Let $L_i,\psi_i$ be their affine and convex
functions from \eqref{tangent}. With $I=I(\ell)$,
\[
  t\nabla f_i=e_i-\ell,\qquad
  t\nabla L_i=e_i-P_i,\qquad
  \sum_iq_i L_i(0)=I.
\]
The last equality follows from $\sum_i\ell_i\nabla f_i=0$ pointwise.
Now take the Gibbs selector $r$ for the \emph{new} scores $PU$ at
temperature $t$, and use $\lambda_i=r_i\rho/q_i$, viewing $r$ as a
function of $U$. By \eqref{tangent} and the entropy inequality,
\[
 L_i(0)+2\Lambda_U((e_i-P_i)/(2t))
       \le 6\big(\kl(\lambda_i\|\rho)+\lambda_i\psi_i\big).
\]
Since $\psi_i(U)=L_i(0)+(\Phi(U)-c_i-(PU)_i)/t$, the average on
the right before multiplication by $6$ is
\[
  I(r)+I+\frac{F_t(U)-\E[rPU]}{t}=I+\frac{D_t}{t}.
\]
This proves \eqref{transitioneq}.

For general $U$ take centered log-concave $U_n$ of compact support
converging to $U$ in $L^1$. For example, on $\{|U|>n\}$ resample
from the law conditioned on the ball, then center the resulting
variable. The minimizing prices stay bounded by comparison with
$c=0$ and the coercive bound above. The objectives converge uniformly
in $c$, since $\Phi(\,\cdot\,;c)$ is $1$-Lipschitz in the maximum
norm. Uniqueness gives convergence of the prices, hence convergence
of the selectors in probability. Boundedness yields $I_n\to I$ and
$P^{(n)}\to P$, so $P^{(n)}U_n\to PU$ in $L^1$ and $D_{t,n}\to D_t$.

Along a subsequence realizing the lower limit of the left side take a
further subsequence with $U_n\to U$ almost surely. For each $i$ the
exponents $(e_i-P_i^{(n)})U_n/(2t)$ converge almost surely to the
corresponding limit. Fatou's lemma for their exponentials, followed
by the logarithm, gives the lower bound by the limiting log transform.
All log transforms are nonnegative by centering, so the same holds
for their weighted sum. This proves \eqref{transitioneq} without
truncating the Laplace comparison.
\end{proof}

\subsection{The second dyadic sum}
\begin{proof}[Proof of Theorem~\ref{zhao}]
We first show, for any centered integrable columns $V\lap U$, with
$U$ log-concave, that
\begin{equation}\label{prior}
                     \gain_q(V)\le64\gain_q(U).
\end{equation}
Set $t=2s>0$ and use $\ell,P,D_t$ for $U$ at $t$.
For $V$ take the Gibbs selector $r$ at $8s$.
Write $I=I(\ell)$, $I'=I(r)$, $J'=\E[r(\Id-P)V]$. We have
\begin{equation}\label{two}
       8s(I'-I)\le J'\le4sI'+6D_t+10sI.
\end{equation}
Indeed, compare $r$ with $rP$ in $F_{8s}(V)$ and use \eqref{markov}
for the lower bound. For the upper bound apply the entropy inequality
with density $r_i/q_i$ and test $(e_i-P_i)V/(4s)$. Summing gives
\[
  J'\le4sI'+4s\sum_i q_i\Lambda_V((e_i-P_i)/(4s)).
\]
Replace $\Lambda_V$ by $\Lambda_U$ and apply Lemma~\ref{transition}.
In particular $4sI'\le6D_t+18sI$.

Use $r$ as a trial selector at $16s$ for $PV$, and $\ell$ at $s$ for $U$.
We obtain
\begin{align*}
 F_{8s}(V)-F_{16s}(PV)
    &\le J'+8sI' \le12sI'+6D_t+10sI
      \le24D_t+64sI,\\
 F_s(U)-F_{2s}(PU)&\ge D_t+sI .
\end{align*}
As $D_t\ge0$, it follows that
\[
 F_{8s}(V)-F_{16s}(PV)
                \le64\big(F_s(U)-F_{2s}(PU)\big).
\]
Repeat this step at $s_j=2^j s_0$, replacing both columns at each step
by their images under the current matrix $P$. Linear images preserve
log-concavity and the Laplace comparison. The label law $q$ is
unchanged. Both sides telescope. The terminal reference term can
be dropped, and the other terminal term is bounded by $F_{8s_N}(V)$
by \eqref{markov}. Hence
\[
                  F_{8s_0}(V)\le64F_{s_0}(U)+F_{8s_N}(V).
\]
Let $N\to\infty$ and then $s_0\downarrow0$ to obtain \eqref{prior}.

Finally, for vectors $V\lap U$ as in the theorem take any finite list
of affine functions $u_i+c_i$. Let $q$ be the law of the first
maximizing index at $V$, discarding zero weights. Apply \eqref{prior}
to the columns of linear parts, which inherit Laplace domination:
\begin{align*}
 \E\max_i(u_i(V)+c_i)
 &\le \gain_q((u_i(V))_i)+qc\\
 &\le64\gain_q((u_i(U))_i)+qc
 \le \E\max_i(64u_i(U)+c_i).
\end{align*}
The fixed marginal is what preserves the offsets. Approximation by
supporting planes as in the proof of Theorem~\ref{general} proves
the result for every finite convex function.
\end{proof}

\subsection*{Use of AI tools}
OpenAI's ChatGPT was used in developing the arguments, checking
calculations and drafting the manuscript. Anthropic's Claude was
used to check an earlier version of the argument.

\end{document}